\documentclass[11pt,reqno]{amsart}
\usepackage{cmap}
\usepackage[T1]{fontenc}
\usepackage{lmodern}
\usepackage{amsmath,amssymb,amsthm,mathtools}
\usepackage[letterpaper,margin=1.1in]{geometry}
\usepackage{microtype}
\usepackage{enumitem}
\usepackage{xcolor}
\usepackage[colorlinks=true,linkcolor=blue,citecolor=blue,urlcolor=blue]{hyperref}
\hypersetup{pdftitle={Tensor categories of Frobenius-Perron dimension pq},
  pdfsubject={Finite tensor categories and quasi-Hopf algebras}}

\newtheorem{theorem}{Theorem}[section]
\newtheorem{proposition}[theorem]{Proposition}
\newtheorem{lemma}[theorem]{Lemma}
\newtheorem{corollary}[theorem]{Corollary}
\newtheorem*{theoremA}{Theorem A}
\newtheorem{remark}[theorem]{Remark}
\newcommand{\C}{\mathcal C}
\newcommand{\D}{\mathcal D}
\newcommand{\Zc}{\mathcal Z}
\newcommand{\Rep}{\mathrm{Rep}}
\newcommand{\FP}{\mathrm{FP}}
\newcommand{\FPdim}{\operatorname{FPdim}}
\newcommand{\Gr}{\mathrm{Gr}}
\newcommand{\End}{\mathrm{End}}
\newcommand{\Id}{\mathrm{Id}}
\newcommand{\Irr}{\mathrm{Irr}}
\newcommand{\Aut}{\mathrm{Aut}}
\newcommand{\Ind}{\mathrm{Ind}}
\newcommand{\one}{\mathbf 1}
\newcommand{\tC}{\widetilde{\C}}
\newcommand{\id}{\mathrm{id}}
\newcommand{\OO}{\mathcal O}

\begin{document}

\title[Tensor categories of Frobenius--Perron dimension $pq$]{Tensor categories of Frobenius--Perron dimension $pq$}

\author{Pavel Etingof}
\address{Department of Mathematics,
Massachusetts Institute of Technology
\newline
77 Massachusetts Avenue,
Cambridge, MA 02139,
USA
}
\email{etingof@math.mit.edu}

\author{Dmitri Nikshych}
\address{Department of Mathematics,
University of New Hampshire
\newline Durham, NH 03824, USA}
\email{ Dmitri.Nikshych@unh.edu}


\begin{abstract}
Let $p$ and $q$ be distinct primes. We prove that every finite
tensor category of Frobenius--Perron dimension $pq$ over an
algebraically closed field of characteristic zero is semisimple.
In particular, every quasi-Hopf algebra of dimension $pq$ over
such a field is semisimple. The proof extends the method of
\cite{egno26} to the product of two distinct primes.
\end{abstract}

\maketitle

\section{Introduction}\label{sec:intro}

Let $p<q$ be primes. The classification of semisimple Hopf algebras
of dimension $pq$ was obtained by Masuoka \cite{M} for $p=2$ and
by Gelaki and Westreich \cite{GW} for $p=3$. Etingof and Gelaki
\cite{EG} settled the general case, showing that every such Hopf
algebra is isomorphic to a group algebra or its dual. Etingof,
Gelaki and Ostrik \cite{EGO} subsequently classified fusion
categories of Frobenius--Perron dimension $pq$.

The problem of removing the semisimplicity assumption for Hopf
algebras remained open for more than two decades. Ng proved
semisimplicity in dimension $2q$ \cite{Ng1} and for odd primes
$p<q\leq 4p+11$ \cite{Ng2}. Recently, Zhen, Liu and Yu \cite{ZLY}
settled the general case. For quasi-Hopf algebras, Bulacu and
Misurati \cite{BM} proved semisimplicity in dimension $6$.

In this note we extend the semisimplicity theorem of \cite{egno26}
from prime dimension to dimension $pq$.

Throughout the paper, $\Bbbk$ is an algebraically closed field
of characteristic zero. We write $C_m=\mathbb Z/m\mathbb Z$.

\begin{theoremA}
Let $\C$ be a finite tensor category over $\Bbbk$ with
$\FPdim\C=pq$, where $p<q$ are primes. Then $\C$ is semisimple.
\end{theoremA}

Since $\FPdim(\Rep H)=\dim_{\Bbbk}H$ for any finite-dimensional
quasi-Hopf algebra $H$, we obtain the following extension of
the result of Zhen, Liu and Yu.

\begin{corollary}\label{cor:quasihopf}
Every quasi-Hopf algebra over $\Bbbk$ of dimension $pq$ is semisimple.
\end{corollary}

By Theorem~A, a complete list of finite tensor categories of
Frobenius--Perron dimension $pq$ up to tensor equivalence can be
recovered from \cite[Theorems~3.1 and~6.3]{EGO}. The classification
over $\mathbb C$ extends to $\Bbbk$ by \cite[Corollary~9.1.8]{EGNO}.

\medskip
\textbf{Outline of the proof.}
We describe the two changes needed to adapt the proof in prime
dimension to dimension $pq$. Assume that $\C$ is integral and
nonsemisimple.

In prime dimension, $\C$ is unimodular by
\cite[Corollary~2.2]{egno26}, so the double dual functor defines
an action of $C_2$. In dimension $pq$ we cannot assume unimodularity.
In Section~\ref{sec:cyclic} we use the action of $C_r$ defined by the
double dual functor, where $r=2\operatorname{ord}(D)$ and $D$ is the
distinguished invertible object of $\C$. The equivariantization $\tC$
is pivotal. The Frobenius--Perron object $Q_0$ of its Drinfeld
center $\D=\Zc(\tC)$ is the unique simple projective object whose
central character is $X\mapsto\FPdim X$.

The second difficulty is arithmetic. In \cite[Section~6]{egno26},
the Frobenius--Perron dimension $d$ of a simple projective object
of $\Zc(\C)$ satisfies $0<d<p$, so $\gcd(d,p)=1$. The analogous
bound $d<pq$ does not imply $\gcd(d,pq)=1$. We therefore extend
the coefficient comparison used there to the family
\[
Q_0\otimes(Q_0\otimes Q_0^*)^{\otimes m},\qquad m\geq1.
\]
Proposition~\ref{prop:multiplicities} relates composition multiplicities
in these objects to weighted power sums of central character values
of simple projectives in a single component of $\D$.
The divisibility of these sums by $p^2q^2$ is reminiscent of the
divisibility of traces in \cite[Lemma~3.3]{ZLY}.
In Section~\ref{sec:proof} we choose $m$ so that the resulting
congruences modulo $p^2$ and $q^2$ give a contradiction.

\medskip
\textbf{AI statement.}
The original version of this paper was written by ChatGPT 6.3 Astra 
in response to the questions of D. N. about tensor 
categories of dimension $pq$. It was then rewritten and checked by the authors, who take sole responsibility for the contents of the paper.

\subsection*{Acknowledgments} The work of P.E. was supported by
the NSF grants DMS-2001318 and DMS-2502467. The work of
D.N.\ was supported by the National Science Foundation
under Grant No.\ DMS-2302267.

\section{Cyclic pivotalization}\label{sec:cyclic}

We use a cyclic version of the pivotalization of
\cite[Remark~3.1]{ENO05}, realized as a full tensor subcategory of
Shimizu's pivotal cover \cite[Section~4.1]{Sh}.\footnote{For a related
construction for Hopf algebras, see \cite[Section~2]{So} and
\cite[Section~6]{NN}.}

Let $\C$ be a finite tensor category with $\FPdim\C=n$.
Put $T=(-)^{**}$, where $X^*$ denotes the left dual of $X$.
Let $D$ be the socle of the projective cover of $\one$, i.e., the
\emph{distinguished invertible object} of $\C$ in the convention of
\cite[Theorem~6.1]{ENO04}. By the categorical Radford formula
\cite[Theorem~3.3]{ENO04}, we have an isomorphism of tensor functors
\[
T^2\cong D\otimes(-)\otimes D^{-1}.
\]
Thus for $r=2\operatorname{ord}(D)$ we can fix a tensor isomorphism
$\gamma\colon\Id_\C\xrightarrow{\sim}T^r$ (cf.\ \cite[(6.14)]{Sh}).

Compatibility of tensor natural isomorphisms with duality
\cite[Lemma~3.2]{Sh} gives
$\gamma_{X^*}=(\gamma_X^*)^{-1}$ and hence
$\gamma_{TX}=T(\gamma_X)$, with the canonical duality identifications
understood. Thus $T$ and $\gamma$ define an action of $C_r$ on $\C$.

The \emph{cyclic pivotalization} $\tC=\C^{C_r}$ consists of pairs
$(X,v)$ with $v\colon X\xrightarrow{\sim}TX$ satisfying
\[
T^{r-1}(v)\circ\cdots\circ T(v)\circ v=\gamma_X.
\]
Its pivotal structure is $j_{(X,v)}=v$. Indeed, $v$ is equivariant
since $(X,v)^{**}=(TX,T(v))$, and $j$ is monoidal by the definition
of the tensor product in $\tC$.

If $\C$ is unimodular, then $r=2$ and we recover Kolt's pivotalization
of $(\C,\gamma)$ \cite[Definition~3.2.1]{K}.

The forgetful functor $F\colon \tC\to\C$ has right adjoint $\Ind$ with
$F\Ind(X)\cong\bigoplus_{i=0}^{r-1}T^iX$. Thus $F$ is surjective and
$\FPdim\tC=rn$ by \cite[Lemma~6.2.4]{EGNO}.

Equip $\D=\Zc(\tC)$ with the pivotal structure induced by $j$.
It is factorizable with $N=\FPdim\D=r^2n^2$
\cite[Theorem~7.16.6 and Proposition~8.6.3]{EGNO}.
The forgetful functors 
$$
\D\to\tC\to\C
$$ 
are surjective, so they preserve
both Frobenius--Perron dimensions and projectives
\cite[Corollary~7.13.11 and Theorem~6.1.16]{EGNO}.

Fix a primitive $r$th root of unity $\zeta\in\Bbbk$.
The object $(\one,\zeta\id_\one)$ of $\tC$ has a central lift $s$ whose
half-braiding is the identity after applying $F$ and the unit constraints.
The powers of $s$ generate a copy of $\Rep(C_r)$ with its
ordinary symmetry. The pivotal structure acts on $s$ by $\zeta$.

For $X,Y\in\D$ and $h\in\End(X\otimes Y)$, recall that the
left partial pivotal trace of $h$ over $X$ is
\[
\operatorname{ptr}^{\,l}_X(h)
=(\operatorname{ev}_X\otimes\id_Y)
(\id_{X^*}\otimes h)
(\id_{X^*}\otimes j_X^{-1}\otimes\id_Y)
(\operatorname{coev}_{X^*}\otimes\id_Y).
\]
Let $u\colon\Id_\D\xrightarrow{\sim}(-)^{**}$ be the Drinfeld
isomorphism \cite[(8.30)]{EGNO} and put $\theta=u^{-1}j$. Then
\begin{equation}\label{eq:sign}
\theta_{s^a}=\zeta^a\id_{s^a},\qquad
\operatorname{ptr}^{\,l}_s(\id_s)=\zeta^{-1}.
\end{equation}

Let $\eta$ be the tensor automorphism of $\Id_\D$ given by
monodromy with $s$, i.e.,
\begin{equation}\label{eq:monodromy}
c_{X,s}c_{s,X}=\id_s\otimes\eta_X,\qquad X\in\D.
\end{equation}
For $a\in C_r$ let $\D_a$ be the full subcategory of objects $X$
such that $\eta_X=\zeta^a\id_X$.

\begin{lemma}\label{lem:grading}
The subcategories $\D_a$ define a faithful $C_r$-grading
\begin{equation}\label{eq:grading}
\D=\bigoplus_{a\in C_r}\D_a,\qquad \FPdim\D_a=rn^2.
\end{equation}
Tensoring with $s$ preserves each homogeneous component.
\end{lemma}

\begin{proof}
By \cite[Lemma~5.1]{egno26}, monodromy identifies the group of
invertible objects of $\D$ with $\Aut_\otimes(\Id_\D)$. Thus $\eta$
has order $r$, so every object decomposes according to the eigenvalues
of $\eta$. These eigenvalues multiply under tensor product since $\eta$
is monoidal. The degrees that occur form a subgroup of $C_r$, which
must be all of $C_r$ since $\eta$ has order $r$. By
\cite[(2)]{egno26}, each component has Frobenius--Perron dimension
$N/r=rn^2$. Finally, $s\in\D_0$ since $c_{s,s}=\id_{s\otimes s}$.
\end{proof}

\begin{lemma}\label{lem:twist}
Tensoring with $s$ acts freely on $\Irr(\D_0)$.
Moreover, the powers $s^a$, $0\leq a<r$, lie in distinct blocks of $\D$.
\end{lemma}

\begin{proof}
For $X\in\Irr(\D_0)$ the balancing identity
\cite[(8.32), (8.35)]{EGNO} gives $\theta_{X\otimes s^a}=\zeta^a\theta_X$
as scalars. Since $\theta_X\ne0$, the orbit has size $r$.
The generalized eigenspaces of $\theta$ give a direct sum decomposition
of $\D$ as an abelian category. Thus \eqref{eq:sign} places the powers
of $s$ in distinct blocks.
\end{proof}

\section{Simple projectives and their codegrees}\label{sec:projectives}

Throughout this section we assume that $\C$ is integral and
nonsemisimple. Thus $\D$ is integral and its unit is nonprojective.

We recall the notation and results of \cite[Sections~3--4]{egno26}
for the factorizable pivotal category $\D=\Zc(\tC)$.

Let $A=\Gr(\D)\otimes_{\mathbb Z}\Bbbk$ be the Grothendieck algebra,
$J\subset A$ the ideal spanned by projective classes, and
$\Pi\subset\Irr(\D)$ the set of isomorphism classes of simple
projective objects. For $X\in\D$ set $d_X=\FPdim X$. For a simple
object $U$ let $P_U$ be its projective cover and denote by $[X:U]$
the multiplicity of $U$ as a composition factor of $X$.

For the reverse braiding, \cite[Corollary~2.12]{GR} gives an
injective algebra homomorphism
\[
\rho\colon A\longrightarrow\End(\Id_\D),\qquad
\rho([X])_Y=\operatorname{ptr}^{\,l}_X(c_{Y,X}c_{X,Y}).
\]
For $V\in\Pi$ let $\omega_V\colon A\to\Bbbk$ be its
\emph{central character}, defined by $\rho(x)_V=\omega_V(x)\id_V$.
The object $V$ forms a block by itself. Write $e_V$ for the
corresponding block projector. By \cite[(4)--(6)]{egno26}, the elements
$q_V=\rho^{-1}(e_V)$ are well defined and
\begin{equation}\label{eq:idempotents}
J^2=\bigoplus_{V\in\Pi}\Bbbk q_V,\qquad
xq_V=\omega_V(x)q_V\quad(x\in A).
\end{equation}

Fix an embedding $\overline{\mathbb Q}\hookrightarrow\Bbbk$.
For a character $\chi\colon A\to\Bbbk$ write $\chi(X)=\chi([X])$.
As an eigenvalue of the integral matrix of multiplication by $[X]$,
$\chi(X)$ is an algebraic integer.

By \cite[Lemma~3.1]{egno26}, the element
\begin{equation}\label{eq:E}
E_\chi=\sum_{U\in\Irr(\D)}\chi(U^*)[P_U]
\qquad\text{satisfies}\qquad
xE_\chi=\chi(x)E_\chi\quad(x\in A).
\end{equation}
The \emph{codegree} of $\chi$ is $f_\chi=\chi(E_\chi)$.
Put $f_V=f_{\omega_V}$ for $V\in\Pi$. By \cite[(9)--(10)]{egno26},
\[
f_V\ne0,\qquad E_{\omega_V}=f_Vq_V\qquad(V\in\Pi),
\]
and there is a unique $Q_0\in\Pi$ whose central character is the
Frobenius--Perron character $\FP$ of $A$. The object $Q_0$ is called
the \emph{Frobenius--Perron object} of $\D$.

We also recall from \cite[Proposition~4.4]{egno26} that if $V\in\Pi$
and $c$ is a positive divisor of $N$ such that $f_V/c$ is an algebraic
integer and $\gcd(d_V,N/c)=1$, then $f_V=N$ and $d_V=d_{Q_0}$.

\begin{lemma}\label{lem:codegree}
For every $V\in\Pi$ the number
\begin{equation}\label{eq:codegree}
a_V:=\omega_V(Q_0)\omega_V(Q_0^*)=\frac{d_V^2 f_V}{N}
\end{equation}
is a nonzero algebraic integer. In particular, $a_{Q_0}=d_{Q_0}^2$.\footnote{For comparison, in a factorizable pivotal fusion category $\D$,
orthogonality of the $S$-matrix gives $f_V=\dim\D/|V|^2$, where
$|V|^2$ is the squared norm of $V$. Thus \eqref{eq:codegree} becomes
\[
a_V=\frac{\dim\D}{\FPdim\D}\,\frac{d_V^2}{|V|^2}.
\]
In particular, $a_{\one}=\dim\D/\FPdim\D$
(cf.~\cite[Proposition~8.22]{ENO05}) and
$a_{Q_0}=(\FPdim Q_0)^2$. Furthermore, $a_V=1$ for all simple
objects $V$ if and only if $\D$ is pseudo-unitary.}
\end{lemma}

\begin{proof}
The identity follows from \cite[Proposition~4.2, (12)]{egno26}.
Since $f_V\ne0$, we have $a_V\ne0$. Also,
$a_V=\omega_V(Q_0\otimes Q_0^*)$ is an algebraic integer.
The last assertion follows from~$\omega_{Q_0}=\nobreak\FP$.
\end{proof}

Taking the left partial pivotal trace over $s$ in
\eqref{eq:monodromy} and using \eqref{eq:sign}, we obtain
\[
\rho([s])=\zeta^{-1}\eta.
\]
Hence
\begin{equation}\label{eq:degree}
\omega_V(s)=\zeta^{a-1}\quad(V\in\Pi\cap\Irr(\D_a))
\qquad\text{and}\qquad Q_0\in\D_1,
\end{equation}
since $\omega_{Q_0}(s)=1$.

We adapt the divisibility argument in \cite[proof of Theorem~5.6]{egno26}.

\begin{lemma}\label{lem:free}
Tensoring with $s$ acts freely on $\Pi$.
For every $V\in\Pi$, $a_{s\otimes V}=a_V$ and $f_V/r^2$ is an
algebraic integer.
\end{lemma}

\begin{proof}
For $V\in\Pi$ and $X\in\Irr(\D_a)$ we have
$\omega_{s\otimes V}(X)=\zeta^a\omega_V(X)$.
Indeed, using the braiding to move $s$ to the right of $V$, we see
from the hexagon identities and \eqref{eq:monodromy} that the double
braiding of $X$ with $s$ contributes the scalar $\zeta^a$.
At $X=Q_0$ the factor is $\zeta$ and $\omega_V(Q_0)\ne0$
by \eqref{eq:codegree}, so every orbit has size $r$. At $X=Q_0^*$ the
factor is $\zeta^{-1}$, proving invariance of $a_V$.

Put $\chi=\omega_V$ and write
\[
E_\chi=\sum_{a\in C_r} E_a,\qquad
E_a=\sum_{U\in\Irr(\D_a)}\chi(U^*)[P_U].
\]
Since $P_U$ belongs to the same component as $U$, $E_a$ has degree $a$.
As $Q_0\in\D_1$, comparing degrees in \eqref{eq:E} gives
$[Q_0]E_a=\chi(Q_0)E_{a+1}$.
Applying $\chi$ and cancelling $\chi(Q_0)\ne0$ gives
$\chi(E_a)=\chi(E_{a+1})$. Thus $\chi(E_a)=f_V/r$ for every $a$.

Let $S$ be a set of representatives of the $\langle s\rangle$-orbits
on $\Irr(\D_0)$. By Lemma~\ref{lem:twist} each orbit has $r$ members.
The terms in $\chi(E_0)$ corresponding to members of the same orbit
are equal since
$P_{s\otimes X}\cong s\otimes P_X$ and $\chi(s^*)\chi(s)=1$. Thus
\[
\frac{f_V}{r^2}=\frac{\chi(E_0)}r
=\sum_{X\in S}\chi(X^*)\chi(P_X)
\]
is an algebraic integer.
\end{proof}

For every integer $m\geq1$, put
\begin{equation}\label{eq:multiplicity}
M_m=
[\oplus_{j=0}^{r-1}s^j\otimes Q_0\otimes(Q_0\otimes Q_0^*)^{\otimes m}: Q_0].
\end{equation}
Equivalently, using the projectivity of $Q_0$, rigidity and braiding,
\[
M_m=\sum_{j=0}^{r-1}\dim\operatorname{Hom}_{\D}
\bigl(s^j\otimes Q_0^{\otimes(m+1)},Q_0^{\otimes(m+1)}\bigr).
\]
The following proposition expresses these multiplicities as weighted
power sums of the numbers $a_V$ defined in \eqref{eq:codegree}.

\begin{proposition}\label{prop:multiplicities}
Let $(V_i)_{i\in I}$ represent the $\langle s\rangle$-orbits
on the simple projectives in $\D_1$, with $V_0=Q_0$. Put
\[
d_i=\FPdim V_i\in\mathbb Z_{>0},\qquad a_i=a_{V_i}.
\]
Then the following hold.
\begin{enumerate}[label=\textup{(\roman*)},itemsep=\smallskipamount]
\item The component $\D_1$ contains a nonprojective simple object.
In particular,
\begin{equation}\label{eq:bound}
\sum_{i\in I}d_i^2<n^2.
\end{equation}
\item We have
\begin{equation}\label{eq:coprime}
a_i=d_i^2=d_0^2\quad\text{if }i=0\text{ or }\gcd(d_i,n)=1.
\end{equation}
\item For every integer $m\geq1$,
\begin{equation}\label{eq:power-sum}
M_m=\frac1{n^2}\sum_{i\in I}d_i^2a_i^m.
\end{equation}
\end{enumerate}
\end{proposition}

\begin{proof}
\textup{(i)} Put $z=\sum_{a=0}^{r-1}[s^a]$. Since $\rho([s])=\zeta^{-1}\eta$,
$\rho(z)$ is $r$ times the projector onto $\D_1$.
If every simple in $\D_1$ were projective, this projector would be
the sum of the corresponding block projectors $e_V$,
so $z\in J^2\subset J$ by \eqref{eq:idempotents} and
injectivity of $\rho$.
Projection onto the block of $\one$ preserves $J$, since each
indecomposable projective lies in one block. By Lemma~\ref{lem:twist},
it sends $z$ to $[\one]$. This would imply that $[\bold 1]\in J$, hence $J=J^2=A$ and $[\bold 1]\in J^2$. On the other hand, 
since $\bold 1$ is not projective, $\rho(J^2)$ annihilates $\bold 1$ by \eqref{eq:idempotents}, a contradiction since $\rho([\bold 1])=1$.
It follows that $\D_1$ contains a nonprojective simple object.
Thus Lemma~\ref{lem:free} and \eqref{eq:grading} give
\[
r\sum_{i\in I}d_i^2
=\sum_{V\in\Pi\cap\Irr(\D_1)}d_V^2
<\sum_{X\in\Irr(\D_1)}d_X\FPdim P_X=rn^2,
\]
which proves \eqref{eq:bound}.

\smallskip
\textup{(ii)} The case $i=0$ follows from Lemma~\ref{lem:codegree}.
Suppose that $\gcd(d_i,n)=1$. By Lemma~\ref{lem:free}, $f_{V_i}/r^2$
is an algebraic integer. Since $\D$ is integral,
$N/r^2=n^2$ and $\gcd(d_i,n^2)=1$, we may apply
\cite[Proposition~4.4]{egno26} with $c=r^2$. It follows that
$f_{V_i}=N$ and $d_i=d_0$, so \eqref{eq:codegree} gives
$a_i=d_i^2=d_0^2$.

\smallskip
\textup{(iii)} Both $Q_0$ and $Q_0^*$ are projective, so
$[Q_0\otimes Q_0^*]\in J^2$. By \eqref{eq:idempotents},
\[
[Q_0\otimes Q_0^*]^m=\sum_{V\in\Pi}a_V^m q_V
\qquad(m\geq1).
\]
Multiplying by $z[Q_0]$ and using \eqref{eq:degree} gives
\[
z[Q_0][Q_0\otimes Q_0^*]^m
=r\sum_{V\in\Pi\cap\Irr(\D_1)}\omega_V(Q_0)a_V^m q_V.
\]
Since $Q_0$ forms a block by itself, the only projective cover
containing $Q_0$ as a composition factor is $P_{Q_0}=Q_0$.
Hence by \eqref{eq:E} the coefficient of $[Q_0]$ in
$q_V=E_{\omega_V}/f_V$ is $\omega_V(Q_0^*)/f_V$.
Thus the coefficient of $[Q_0]$ in $z[Q_0][Q_0\otimes Q_0^*]^m$ is 
\[
r\sum_{V\in\Pi\cap\Irr(\D_1)}\frac{a_V^{m+1}}{f_V}
=\frac{1}{rn^2}\sum_{V\in\Pi\cap\Irr(\D_1)}d_V^2a_V^m
=\frac1{n^2}\sum_{i\in I}d_i^2a_i^m,
\]
where the first equality follows from \eqref{eq:codegree} and
the second from Lemma~\ref{lem:free}. On the other hand, for
$X=Q_0\otimes(Q_0\otimes Q_0^*)^{\otimes m}$ the same coefficient is
\[
\sum_{j=0}^{r-1}[s^j\otimes X:Q_0]
=M_m.
\]
 This proves \eqref{eq:power-sum}.
\end{proof}

\section{Proof of the main theorem}\label{sec:proof}

\begin{proof}[Proof of Theorem~A]
Suppose first that $\C$ is integral and that $\FPdim\C=n=pq$.
Assume, for a contradiction, that $\C$ is not semisimple.
With the notation of Proposition~\ref{prop:multiplicities}, choose a number
field $K$ containing all $a_i$.
For each prime $\ell\mid n$, let $\OO_\ell$ be
the localization of $\OO_K$ at a prime above $\ell$.
Choose $m\geq1$ so that each $a_i^m$ is $0$ or $1$ in every
$\OO_\ell/\ell^2\OO_\ell$. Such an $m$ exists since in a finite local
ring every nonunit is nilpotent and every unit has finite order.

For $\ell=p,q$, let $I(\ell)$ consist of those $i\in I$ for which
$\ell\nmid d_i$ and $a_i$ is a unit in $\OO_\ell$.
Modulo $\ell^2\OO_\ell$, the term $d_i^2a_i^m$ equals $d_i^2$ for
$i\in I(\ell)$ and zero otherwise.

Put $I'=I(p)\cup I(q)$. If $\gcd(d_i,n)=1$, then $a_i=d_i^2$
by \eqref{eq:coprime}, so $i$ belongs to both sets. Thus for
$i\in I(p)\setminus I(q)$ we have $q\mid d_i$, since $p\nmid d_i$.
Similarly, $p\mid d_i$ for $i\in I(q)\setminus I(p)$.
Hence replacing $I(\ell)$ by $I'$ in the sum of the $d_i^2$ adds only
multiples of $\ell^2$. Using \eqref{eq:multiplicity} and
\eqref{eq:power-sum}, we obtain
\[
\sum_{i\in I'}d_i^2
\equiv\sum_{i\in I(\ell)}d_i^2
\equiv\sum_{i\in I}d_i^2a_i^m
=n^2M_m\equiv0\pmod{\ell^2\OO_\ell}.
\]
Since $\ell^2\OO_\ell\cap\mathbb Z=\ell^2\mathbb Z$, the sum over
$I'$ is divisible by $p^2q^2$. But $0\in I'$ since $a_0=d_0^2$ and
$0<d_0<pq$ by \eqref{eq:coprime} and \eqref{eq:bound}. Thus the sum
is positive and, by \eqref{eq:bound}, strictly less than $p^2q^2$,
a contradiction.

Suppose now that $\C$ is not integral. By the proof of
\cite[Proposition~2.1]{egno26}, $\C$ admits a faithful
$C_2$-grading $\C=\C_0\oplus\C_1$. By \cite[(2)]{egno26},
$\FPdim\C_0=pq/2$. Since this is an algebraic integer, $p=2$.
Thus $\FPdim\C_0=q$ is prime, so $\C_0$ is semisimple by
\cite[Theorem~A]{egno26}. As the grading is a direct sum of
abelian categories, the unit is projective in $\C$. Hence
$\C$ is semisimple.
\end{proof}

\begin{remark}  {\rm Proposition~\ref{prop:multiplicities} with $m=1$
gives a short proof of semisimplicity of a finite tensor category of prime dimension, 
bypassing the pivotality argument of \cite[Section~5]{egno26}. Indeed, if $\FPdim\C=p$
is prime and $\C$ is nonsemisimple, then $\C$ is integral by
\cite[Proposition~2.1]{egno26}. By \eqref{eq:bound},
$0<d_i<p$ for every $i$, so \eqref{eq:coprime} and
\eqref{eq:power-sum} give
\[
M_1=\frac{d_0^2}{p^2}\sum_{i\in I}d_i^2\in\mathbb Z.
\]
Since $p\nmid d_0$, we get $p^2\mid\sum_{i\in I}d_i^2$,
contrary to \eqref{eq:bound}.}
\end{remark} 


\end{document}